\documentclass[12pt]{article}
\usepackage{mathrsfs}
\usepackage{graphicx}
\usepackage{amsmath}
\usepackage{amssymb}
\usepackage{amsthm}

\usepackage{thmtools}
\usepackage{amsfonts}

\usepackage[utf8]{inputenc}
\usepackage{tikz-cd}
\usetikzlibrary{tikzmark,quotes}
 
\usepackage{hyperref}
\hypersetup{
    colorlinks=true,
    linkcolor=blue,
    filecolor=blue,      
    urlcolor=cyan,
}

\usepackage{bbding}
\usepackage{CJK,CJKnumb}
\usepackage{comment}
\usepackage{mathtools}
\usepackage{xcolor}

\usepackage{etoolbox}
\patchcmd{\thebibliography}{\chapter*}{\section*}{}{}
\usepackage{ltablex}
\usepackage{float}
\usepackage[nospace,noadjust]{cite}
\usepackage{calc}
\usepackage{geometry}
\usepackage{cite}
\usepackage{tikz-cd}

\usepackage{indentfirst}
\usepackage{longtable}

\allowdisplaybreaks

\numberwithin{equation}{section} %\usepackage{geometry}

\DeclareMathOperator{\Supp}{Supp}

\newtheorem{definition}{Definition}[section]

\newtheorem{theorem}[definition]{Theorem}

\newtheorem{proposition}[definition]{Proposition}

\newtheorem{lemma}[definition]{Lemma}

\newtheorem{question}[definition]{Question}

\newcommand{\Qbar}{ \overline{\mathbb{Q}}}

\newcommand{\bP}{\mathbb{P}}

\newcommand{\Addresses}{{% additional braces for segregating \footnotesize
  \bigskip
  \footnotesize
  \noindent Keping Huang, \textsc{Institute for Advanced Studies in Mathematics, Harbin Institute of Technology, Harbin 150001, Heilongjiang, China}\\
    \noindent \textit{E-mail address}: \texttt{kphuang@hit.edu.cn}
\bigbreak
  \noindent Junyi Xie, \textsc{Beijing International Center for Mathematical Research, Peking University,
Beijing 100871, China} \\
   \noindent \textit{E-mail address}: \texttt{xiejunyi@bicmr.pku.edu.cn}
}
}

\title {Integral points on the orbits for endomorphisms of projective spaces}

\author{\textsc{Keping Huang and Junyi Xie}}

\date{\vspace{-2em} }

\begin{document}
\maketitle

\def\Z{{\bf Z}}
%{Split Case, over $ \mathbb{C}$}  \hfill Authors
%\vspace{1em}

%%PLEASE PUT YOUR ABSTRACT HERE
\begin{abstract}
Let $k$ be a number field and let $S$ be a finite set of places that contains all the archimedean ones. 
Suppose $f$ is an endomorphism of $\bP^2$ of degree at least $2$
and $H$ is an irreducible divisor, both defined over $k$. 
For any initial point $P \in \bP^2(k)$ with Zariski dense orbit, 
we show that there is an integer $r$ such that if the set 
%$$\{m\in \mathbb{N}~|~f^{m+n_1}(P), \dots, f^{m+n_r}(P)~\text{are all }(H,S)\text{-integral}\}$$ is infinite, 
   $$  \{ m \in \mathbb{N}~|~f^{m}(P), f^{m + 1}(P)\dots, f^{m + r}(P)~\in  R \}$$ is infinite, 
then either $H$ is exceptional or $H$ goes through an exceptional point. 
We also prove a result in higher dimensions under a stronger assumption. 
These provide generalizations of a weak version of Silverman's result in $\bP^1$. 
\end{abstract}
%%THE END OF ABSTRACT

% ==========================================
\section{Introduction}
% ==========================================

In \cite{Sil93}, Silverman proved the following celebrated theorem. 

\begin{theorem}
\label{thm: Silverman}
    Let $k$ be a number field and let $S$ be a finite set of places of $k$ that contains all the archimedean ones. 
    Let $f: \bP^1 \rightarrow \bP^1$ be a rational function defined over $k$ of degree at least $2$. 
    Suppose $P \in \bP^1(k)$. 
    If the orbit $O_f(P)$ contains infinitely many $S$-integral points, then $f^2$ is a polynomial. 
\end{theorem}

The proof idea of Theorem \ref{thm: Silverman} is as follows: the set $\mathcal{O}_{k,S}$ 
of $S$-integral points can be viewed as a set of $(\infty, S)$-integral points (see Definition \ref{def: integral} below) and hence approximate $\infty$ very well inside $S$. 
In order that $f^N(P)$ approximates $\infty$ very well, 
the point $f^{N-n}(P)$ must approximate $f^{n*}(\infty)$ very well. 
As long as the point $\infty$ is not exceptional for $f$, 
we can fix $n$ such that $f^{n*}(\infty)$ contains at least $3$ points. 
Then we have infinitely many points that approximate  $f^{n*}(\infty)$ very well, 
contradicting Roth's Theorem. 

In higher dimensions, the Diophantine approximation related with this problem is much more difficult. 
There have been many papers that explore various aspects of the issues around Silverman's theorem. 
Yasufuku \cite{Yas15} showed that in high dimensions, assuming Vojta's Conjecture and very weak conditions, the finiteness result in Silverman's work still holds. 
Along this line, the work of Mello \cite{Mel25} and Yasufuku \cite{Yas25} proved several results that assume $m$-subgeneral positions of certain pullbacks and do not assume Vojta's Conjecture, 
but the condition on $m$-subgeneral position is not straightforward to verify. 
See \cite{CSTZ15, LY19, Mat23, GN24, Yas25, MY26} for other relevant work. 
In particular, Levin and Yasufuku proposed the following question. 

\begin{question}
Let \(f:\mathbb{P}^n\to\mathbb{P}^n\) be an endomorphism
defined over a number field $k$.
Let \(S\) be a finite set of places of \(k\) containing the archimedean places, and 
let \(D\) be a nontrivial effective divisor on \(\mathbb{P}^n\).
    Suppose that, for some point \(P\), the set 
$\mathcal{O}_{f}(P)
  \cap
  (\mathbb{P}^n\setminus D)(\mathcal{O}_{k,S})$ is Zariski dense in $\mathbb{P}^n$, 
does there exist a nonempty proper Zariski-closed subset
\(Z\subsetneq\mathbb{P}^n\) that is completely invariant
under \(f\)?
\end{question}

Roughly speaking, the problem in dimension $2$ and higher has the following difficulties. 
First, let $H$ be a hypersurface at infinity, if the divisor $f^{n*}(H)$ does not have many components, 
there are very few results for the degeneracy of $(f^{n*}(H), S)$-integral points 
(see \cite{Zan05} for example). 
Second, if the divisor $f^{n*}(H)$ has many components 
and the components are in general position, 
one can apply the result of \cite{CZ04} or \cite{Lev09} to prove that the integral points are not Zariski dense. 
But they might not be in general position and hence the tools from Diophantine approximation might not be sufficient for it. 
Fortunately for surfaces, this issue of general positions can be fixed in many cases. 
In the spirit of gcd results in the sense of \cite{Sil87}, 
one can ignore intersection  points  if the intersection is not too concentrated. 
In dimensions $3$ or larger, a stronger assumption on the hyperplane $H$ guarantees that we have proper intersection, which allows us to apply the approximation results in \cite{Aut11} or \cite{RW20}. 

The main result of this paper is the following first attempt to attack Levin and Yasufuku's question. 
Note that we do not assume any condition of subgeneral positions or Vojta's Conjecture. 

\begin{theorem}
\label{thm: main}
    Let $k$ be a number field, let $S$ be a finite set of places of $k$ containing all the archimedean ones. Let $f$ be an endomorphism of $\bP^2$ defined over $k$ of degree at least $2$ and let $H$ be an irreducible divisor over $k$. 
    Let $R$ be  a set of $(H,S)$-integral points. 
    Assume that %the exceptional set $\mathcal{E}_f$ is empty    
    %the line $ H := \{x_0  = 0\}$ 
    $H$ is not exceptional and $H$ does not contain any  exceptional point. % and $H$ is not preperiodic, 
    Then  there is a positive integer $r$ such that for any initial point $P \in \bP^2(k)$ with Zariski dense orbit, 
%    and any set $R$ of $(H,S)$-integral points, 
    the set 
   $$  \{ m \in \mathbb{N}~|~f^{m}(P), f^{m + 1}(P)\dots, f^{m + r}(P)~\in  R \}$$
    is finite. 
\end{theorem}

We also prove a more direct generalization of Silverman's result in a special case.

\begin{theorem}
    \label{thm: Joe}
    
    Let $k$ be a number field, let $S$ be a finite set of places of $k$ containing all the archimedean ones. 
    Let $f$ be an endomorphism of $\bP^2$ defined over $k$ of degree at least $2$.  
  %  Assume that %the exceptional set $\mathcal{E}_f$ is empty    
    Let $ H $ be an irreducible divisor over $k$ that is invariant but not exceptional and does not contain any exceptional points.  % and $H$ is not preperiodic, 
    Let $R$ be any set of $(H,S)$-integral points. 
    Then for any initial point $P \in \bP^2(k)$ with Zariski dense orbit, 
    the set 
    $\{ m \in \mathbb{N}~|~f^m(P) \in R \}$
    is finite. 
\end{theorem}

The proof idea of \ref{thm: main} is as follows. 
If we have infinitely many points that simultaneously approximate many of the divisors $f^{n*}(H)$ very well, 
then they approximate four of the divisors very well. 
As explained above, the difficulty comes from the fact that they might not be in general position. 
By the theory of Silverman \cite{Sil87}, approximating two divisors (for example) is equivalent to approximating a divisor and the intersection subscheme. 
Furthermore, if the intersection subscheme is zero-dimensional, 
a point can approximate at most one of its irreducible components. 
As long as the divisors $f^{n*}(H)$ are not exceptional and never go through any exceptional point, the intersections among them  spread out in the sense that the degree of each component of the intersection subschemes is negligible compared to the degree of $f^{n*}(H)$. 
%As the number $n$ increases, the contribution from the intersection points will be negligible. 
Therefore all the intersection points can essentially be ignored, and we only have to approximate one divisor at a time. 
This allows one to apply the approximation results of Corvaja-Zannier \cite{CZ04'} or Evertse-Ferrette \cite{EF08}. 
After a careful investigation of the exceptional set, one can prove the desired result when the orbit is Zariski dense. 
In addition, under the assumption of Theorem \ref{thm: Joe}, 
we have many components in a single pullback $f^{n*}(H)$ and can choose $r = 1$. 

The organization of this paper is as follows. 
Section \ref{sec: prelim} contains preliminary material on integral points, multiplicities, and a technical result on the degree mentioned in the previous paragraph. 
Section \ref{sec: proof} is devoted to the proof of Theorems 
\ref{thm: main} and \ref{thm: Joe}. 
We include a result on $\bP^n$ in Section \ref{sec: higher}. 
In Section \ref{sec: questions}, we propose some questions for further exploration. 

\section{Preliminaries}
\label{sec: prelim}

\subsection{Integral points}

\begin{definition}
\label{def: integral}
     Let $k$ be a number field and let $S$ be a finite set of places of $k$ that contains all the archimedean ones. 
     Let $X$ be a variety defined over $k$ and let $D$ be an effective divisor defined over $k$. 
     We say that a set $R \subset X(k)$ is a set of {\emph {$(D,S)$-integral points}}
     if there are positive constants $\{c_v\}$ for all $v\notin S$ such that 
     \begin{itemize}
         \item $c_v = 0$ for all but finitely many $v\notin S$,
         \item for all $v\notin S$ and for all $P\in R$, we have 
         $\lambda_{D,v}(P) \le c_v$. 
     \end{itemize}
\end{definition}

It follows from Definition \ref{def: integral} that $\sum_{v \in S} \lambda_{D,v}(P) = h_D(P) + O(1)$ where the implied constant depends only on $R$ and the choice of $h_D$ and $\lambda_{D,v}$. 
Therefore $(D,S)$-integral points approximate the divisor $D$ very well inside $S$.

We need the following functoriality result for local and global heights. 

\begin{lemma}\cite[Theorems B.3.2 and B.8.1]{HS00}
\label{lem: functoriality}
    Let $X$ be a projective variety, 
    let $f$ be an endomorphism of $X$, 
    and let $D$ be an effective divisor of $X$, 
    all  defined over a number field $k$. Then for all $P \in X(k)$, one has
		\begin{align*}
		h_{f^*D}(P) &= h_{D}(f(P)) + O(1),\\
		\lambda_{f^*D, v}(P) &= \lambda_{D, v}(f(P)) + O(1)
		\end{align*}
		for all $v\in M_k$, where the implied constants depend only on the choice of the Weil functions and the height functions. 
\end{lemma}

It follows that if $f(R)$ is a set of $(D, S)$-integral points, 
then $R$ is a set of $(f^*D,S)$-integral points.

\subsection{Weil function for closed subschemes}

In \cite{Sil87}, Silverman generalized the Weil height machine for Cartier divisors to height functions on projective varieties with respect to closed subschemes. 
More precisely, let $X$ be a projective variety over a number field $k$, and let $Z(X)$ denote the set of closed subschemes of $X$. 
Note that the closed subschemes $Y \in Z(X)$ are in one-to-one correspondence with quasi-coherent ideal sheaves 
$\mathcal{I}_Y \subseteq \mathcal{O}_X$, and we identify a closed subscheme $Y$ with its ideal
sheaf $\mathcal{I}_{Y}$. Silverman assigned to each $Y \in Z(X)$ and each place $v\in M_k$ a local height function $\lambda_{Y,v}$, 
and to each $Y \in Z(X)$ a global height function $
h_Y=\sum_{v\in M_k}\lambda_{Y,v}$ that generalizes the Weil height machine for Cartier divisors.

\begin{theorem}\label{thm: subscheme}(\cite{Sil87})
Let $X$ be a projective variety over a number field $k$. There are maps
\begin{equation*}
    \begin{aligned}
\lambda:  Z(X) \times M_k &\rightarrow \{\text{functions }X(\overline{k}) \rightarrow [0,+\infty] \},\\
h: Z(X) &\rightarrow \{\text{functions }X(\overline{k}) \rightarrow [0,+\infty] \},
    \end{aligned}
\end{equation*}
satisfying the following properties:
\begin{enumerate}
    \item   If $W,Y \in  Z(X)$ satisfy $W \subseteq Y$, then $h_W \le h_Y+O(1)$ and $\lambda_{W,v} \le \lambda_{Y,v}+O(1)$ for all $v\in M_k$. 
    \item  If $ W,Y \in Z(X)$ satisfy $\mathrm{Supp}(W) \subseteq \mathrm{Supp}(Y)$,
    then there exists a constant $C$  
such that $h_W \le C \cdot h_Y+O(1)$ and $\lambda_{W,v} \le C \cdot \lambda_{Y,v}+O(1)$ for all $v\in M_k$. 
		\item For all $W,Y\in Z(X)$, we have $h_{W+Y}=h_W+h_Y+O(1)$ and $\lambda_{W+Y,v}=\lambda_{W,v}+\lambda_{Y,v}+O(1)$ for all $v\in M_k$.
    \item Let $f: X \rightarrow X$ be an  endomorphism of $X$ defined over $k$, and let $Y \in Z(X)$. Then
		\begin{align*}
		h_{f^*Y} &= h_{Y}\circ f+O(1),\\
		\lambda_{f^*Y,v} &= \lambda_{Y,v}\circ f+O(1),
		\end{align*}
		for all $v\in M_k$. 
\end{enumerate}
\end{theorem}

Here, $Y\subset Z$, $Y+Z$, and $\phi^*Y$ are all defined in terms of the associated ideal sheaves (see \cite{Sil87}).

% ==========================================
\subsection{Algebraic tools}
% ==========================================

\begin{lemma}
    \label{lem: common component}
    Let $f$ be an endomorphism of $\bP^2$ of degree $d \ge 2$ and let $H$ be an irreducible divisor that is forward invariant and not totally ramified. 
   % and let $D_n = f^{n*}(H)$. 
    Then there is an effective divisor $D'\le f^*(H)$ such that $f^{m*}(D')$ and $f^{\ell*}(D')$ have no irreducible components in common whenever $m \neq \ell$. 
    %sufficiently large $d$ and sufficiently large 
    %the total degree of common irreducible components in $\frac{1}{d^{n}}D_{n}$ and $\frac{1}{d^{n + k}}D_{n+k}$
    %is at most $\varepsilon $ in both of them. 
\end{lemma}

\begin{proof}
%Replacing $f$ by an iterate, we may assume that $H$ is forward invariant under $f$ and the ramification index of $f$ at $H$ is  $a \le d-1$. 

Write $f^*(H) = a H + D'$ where $D'$ has no irreducible components in common with $H$. 
Then $D'$ is preperiodic but not periodic. 
Therefore
\begin{align*}
    f^{2*}(H) &= a^2 H + a D' + f^*(D'), \\
    \dots \\
    f^{n*}(H) &= a^{n} H + a^{n-1} D' + \dots + af^{(n-2)*} (D') + f^{(n-1)*} (D'). 
\end{align*}
We claim that for $m < \ell$, 
$f^{m*}(D')$ and $f^{\ell*}(D')$ don't have any irreducible components in common. 
In fact, if $C \in \Supp f^{m*}(D') $ and $C \in \Supp f^{\ell*}(D')$. Then $f^{(\ell - m)}(D') = D'$, contradicting the fact that $D'$ is not periodic. 
\end{proof}

 \begin{comment}
        
    and let $P \in X$ be a closed point with Zariski dense orbit. 
    Let $\{Z_n\}_{n=n_0}^\infty$ be a nested sequence of proper Zariski-closed subsets of $X$. Assume that $Z_{n+1} \subseteq \mathrm{Supp}(f^*(Z_n))$. Then
    \begin{itemize}
        \item the sequence $\{Z_n\}$ stabilizes, that is, there exists an $n_0'$ such that $Z_n = Z_{n_0'} =: Z$ for all $n \ge n_0'$;
        \item the set $Z$ is $f$-invariant. 
        \item the orbit of $P$ never intersects $Z$. 
    \end{itemize}
\end{comment}

To control the exceptional set, we prove the following lemma. 

\begin{lemma}
    \label{lem: noetherian}
    Let $f$ be an endomorphism of a variety $X$ defined over a number field $k$ and let $S$ be a finite set of places of $k$ that contains all the archimedean ones. 
    Let $D$ be an effective divisor defined over $k$ and let $R$ be a set of $(D,S)$-integral points. 
    Let $D_n = f^{n*}(D)$. 
    Assume that there are positive integers $n_0, t$ such that 
%    for the set 
%    $$ B := \{ m \in \mathbb{N}~|~f^{m + n_0}(P), f^{m + n_0 + 1}(P)\dots, f^{m + n_0 + t}(P)  \in  R \},$$
%    the subset $\{f^m(P)~|~m \in B\}$ of the orbit
    any set of $(D_{n_0} + D_{n_0 + 1} + \dots + D_{n_0 + t}, S)$-integral points
    is contained in the union of a proper Zariski-closed subset $Z'$ and a finite set.
 Then there is a positive integer $r \ge t$ such that for all $P\in X(k)$ with Zariski dense orbit, 
    the set 
    $$  \{ m \in \mathbb{N}~|~f^{m + n_0}(P), f^{m + n_0 + 1}(P)\dots, f^{m + n_0 + r}(P)~\in  R \}$$
    is finite. 
 %   $$ \{m \in \mathbb{N}~|~f^m(P) \in R\}$$
\end{lemma}

\begin{proof}
   % Choose a sufficiently large $n_0$ as in the statement of Theorem \ref{thm: key} (where the variable was $n$). 
    For each $ n \ge n_0 + t$, % by Theorem \ref{thm: key}, 
   by assumption, any set of $(D_{n_0} + D_{n_0 + 1} +  \dots + D_{n-1} + D_{n}, S)$-integral points is contained in the union of a proper Zariski-closed subset $Z_n$ and a finite set.  
    Since $\mathrm{Supp}(D_{n_0} + D_{n_0 + 1} +  \dots + D_{n-1} + D_{n}) \subseteq \mathrm{Supp}(D_{n_0} + D_{n_0 + 1} +  \dots + D_{n} + D_{n + 1})$, 
    one can choose $Z_n$'s in such a way that $Z_{n+1} \subseteq Z_n$. 
    Furthermore, since 
    \begin{equation*}
        \begin{aligned}
            \mathrm{Supp}(f^*(D_{n_0} + D_{n_0 + 1} +  \dots + D_{n-1} + D_{n}))
            &= \mathrm{Supp}(D_{n_0 + 1} +  \dots + D_{n} + D_{n + 1}))\\
            & \subseteq \mathrm{Supp}(D_{n_0} + D_{n_0 + 1} +  \dots + D_{n} + D_{n + 1}),
        \end{aligned}
    \end{equation*}
     we can  let $ Z_{n + 1} \subseteq  \mathrm{Supp}(f^*(Z_{n}))$ for all $n \ge n_0$. 
    By the ascending chain condition for ideals, 
    there is an $n_1 \ge n_0 + t$ such that $Z_n = Z_{n_1}$ for all $n \ge n_1$. 
    Let $Z = Z_{n_1}$ and it follows that $Z$ is $f$-invariant. 
    If some $f^m(P) \in Z$, then $f^{m+1}(P), f^{m+2}(P), \dots \in Z$, 
    contradicting the assumption that the orbit of $P$ is Zariski dense. 
    So the orbit never lands in $Z$. 
    Let $R'$ be a set of $(D_{n_0} + D_{n_0 + 1} +  \dots + D_{n_1} , S)$-integral points. 
%Since the height of $f^m(P)$ grows to infinity as $m$ grows, by the Northcott property, 
By Lemma \ref{lem: functoriality}, the set
     $$\{ m \in \mathbb{N}~|~f^{m + n_0}(P), f^{m + n_0 + 1}(P), \dots, f^{m + n_0 + (n_1 - n_0)}(P) \in R \} $$
     is contained in the union of $\{m\in \mathbb{N}~|~f^m(P) \in R'\}$ and a finite set. But the former set is contained in the union of $ \{m\in \mathbb{N}~|~f^m(P) \in Z\} = \emptyset$ and a finite set. So $B$ is finite. 
\end{proof}

The following proposition will be useful for a gcd-type estimate later. One might apply the method in \cite{Fav00} to obtain a stronger upper bound. 
See Lemma 3.12 of \cite{HLX24} for a related result. 

\begin{proposition}
\label{prop: vanishing}
Let $f$ be an endomorphism of $\bP^2$ of degree at least $2$ defined over $\Qbar$. 
    Let $Y$ be a non-exceptional point of $f$ defined over $\Qbar$, considered as a subscheme of $\bP^2$. 
    Let $Y_{-n}$ be a closed subscheme of $f^{n*}(Y)$. 
    Then for all sufficiently large $n$, and for each point 
    $Q_{-n} \in   \mathrm{Supp}(Y_{-n})$, 
    there exists a (possibly non-reduced) hyperplane defined over $\Qbar$ of degree at most $\lceil 1.43 ( \sqrt{d^2-1})^n \rceil$ 
    that vanishes at the localization $(Y_{-n})_{Q_{-n}}$. 
\end{proposition}

\begin{proof}
    Since the point $Y$ is not exceptional, so are all forward images of $Q_{-n}$. 
    Suppose there are $s$ totally ramified points of $f$. 
    Since the point $Q_{-n}$ is wandering, 
    its forward orbit passes each totally ramified point at most once. 
    So we have the multiplicity 
    $$e(Q_{-n}, f^n) 
    = \prod_{i = 1}^{n} e(f^i(Q_{-n}), f) 
    \le (d^2 -1 )^{n-s} (d^2)^s \le 1.01(d^2 -1 )^{n} $$
    for all sufficiently large $n$. 
    For those $n$ the multiplicity of $Y_{-n}$ at $Q_{-n}$ is bounded by $ 1.01(d^2 -1 )^{n}$. 

    We may assume temporarily that $Q_{-n}$ is the origin at the affine plane. 
    Let $N$ be a positive integer and 
    consider% the $\Qbar$-linear space $V_N$ 
    the set $B_N$ of monomials in $x$ and $y$ of degree at most $N$. 
    Then 
    $$\#B_N = 1 + 2 + \dots + (N+1) > \frac{N^2}{2}.$$
    For all sufficiently large $n$, if $ N = \lceil 1.43 (\sqrt{d^2-1})^n \rceil$, then 
    $$\#B_N > \mu_{Q_{-n}} (Y_{-n}) 
    = \dim \mathcal{O}_{Q_{-n}, \bP^2} /  I((Y_{-n})_{Q_{-n}}) .$$
    So $B_N$ is a $\Qbar$-linearly dependent set in $\mathcal{O}_{Q_{-n}, \bP^2} / I((Y_{-n})_{Q_{-n}}) $. 
    It follows that there is a polynomial defined over $\Qbar$ of degree at most $N$ that vanishes at $(Y_{-n})_{Q_{-n}}$. 
\end{proof}

\subsection{Dynamical tool: the weak Dynamical Mordell-Lang theorem}

To prove a higher-dimensional result, we need the following weak Dynamical Mordell-Lang result of the second author. 
See also \cite{Fav00'}, \cite{Fav00'}, and \cite{Gig14} for relevant results.

\begin{theorem}\cite{Xie23}
%Theorem 5.1 (Weak DML). 
\label{thm: WeakDML}
Let $X$ be a variety and let $f$ be an endomorphism of $X$. 
Let $x$ be a point in $X(k)$ with $\overline{O_f(x)} = X$. Let $V$ be a proper subvariety of $X$. Then $\{n \geq 0 \mid f^n(x) \in V\}$ is of Banach density zero in $\mathbb{Z}_{\geq 0}$; i.e. for every sequence of interval $I_n$, $n \geq 0$ in $\mathbb{Z}_{\geq 0}$ with $\lim_{n \to \infty} \#I_n = +\infty$, we have
$$
\lim_{n \to \infty} \frac{\#\left( \{n \geq 0 \mid f^n(x) \in V\} \cap I_n \right)}{\#I_n} = 0.
   \eqno \qed
$$
\end{theorem}

\section{The case of $\bP^2$}
% ==========================================
\label{sec: proof}

%\label{sec: notation}
\subsection{The key technical result}

First, we need a technical result regarding integral points that involves the dynamics of the boundary $H$, 
but does not involve the initial point $P$. 

\begin{theorem}
\label{thm: key}
    Let $k$ be a number field and let $S$ be a finite set of places of $k$ containing all the archimedean ones.   
    Let $f$ be an endomorphism of $\bP^2$ of degree at least $2$ defined over $k$ and let $H$ be an irreducible divisor defined over $k$.  
    %and let $R$ be a set of $(H,S)$-integral points. 
    Assume that 
     $H$ is not periodic and does not contain any exceptional point, % and $H$ is not preperiodic, 
    then for all sufficiently large $n$, 
    %and for any initial point $P \in \bP^2(k)$ with Zariski dense orbit, 
    there is  a Zariski closed proper subset $Z$ of $\bP^2$ such that 
%    for the set 
%    $$ B := \{ m \in \mathbb{N}~|~f^{m + n}(P), \dots, f^{m + n+3}(P) \in  R \},$$
%    the subset $\{f^m(P)~|~m \in B\}$ of the orbit
any set $R$ of $(D_{n} + D_{n + 1} + D_{n + 2} + D_{n + 3}, S)$-integral points
    is contained in the union of $Z$ and a finite set. 
\end{theorem}

\begin{proof}

%To obtain a good approximation inequalities, 
%We shall choose a sufficiently $n$ and 
Let $D_n = f^{n*}(H)$ for any $n\in \mathbb{N}_+$. 
Consider the divisors $D_n, D_{n+1},  \allowbreak D_{n+2}, D_{n+3}$. 
Choose $1\le b_i \le d^3$ such that $b_i D_i$ are all linearly equivalent to an ample divisor $D$. 
Let $P' \in R$, and we have % for any $\varepsilon>0$,
\begin{align*}
\sum_{v\in S} \sum_{i = 1} ^ 4 \lambda_{b_i D_{i},v}(P')
&= \sum_{i = 1} ^ 4  h_{b_iD_i}(P') + O(1)
%&
= 4h_D(P')+O(1),
\end{align*}
where $O(1)$ depends on $R$ and the choices of $\lambda_{b_iD_i,v}, h_{b_iD_i}$, and $h_D$ (but not $P'$).

%Let $P'\in R$. 
For $v\in S$, let 
$\{1_v,2_v,3_v,4_v\}=\{n, n+1, n+2, n+3\}$ be such that
$$
\lambda_{b_{1_v}D_{1_v},v}(P')\geq \lambda_{b_{2_v}D_{2_v},v}(P')\geq \lambda_{b_{3_v}D_{3_v},v}(P') \geq \lambda_{b_{4_v}D_{4_v},v}(P'). 
%\geq \lambda_{b_{5_v}D_{5_v},v}(P).
$$
Then for any given $\varepsilon$, %up to $O(1)$, 
we have
\begin{align*}
\sum_{v\in S} \sum_{i = n} ^ {n+3} \lambda_{b_i D_{i},v}(P')
%\left(\lambda_{b_{1_v}D_{1_v},v}(P)+ \sum_{i = 1}^4 \lambda_{b_{i_v}D_{i_v},v}%(P)\right)\\
%&=\sum_{v\in S} \sum_{i = 1} ^ 4 \left(\lambda_{b_{1_v}D_{i_v},v}%(P)+\lambda_{b_{j_v}D_{j_v},v}(P)\right)+O(1)\\
&\le \sum_{v\in S} \left( \lambda_{b_{1_v}D_{1_v},v}(P') 
%+ \lambda_{b_{2_v}D_{2_v},v}(P') + %\sum_{i = 3} ^ 4 
+ 3  \lambda_{b_{2_v}D_{2_v},v}(P') \right)\\
&= \sum_{v\in S} \left( \lambda_{b_{1_v}D_{1_v},v}(P') 
%+ \lambda_{b_{2_v}D_{2_v},v}(P') + %\sum_{i = 3} ^ 4 
+ 3 \min \{\lambda_{b_{1_v}D_{1_v},v}(P'),\lambda_{b_{2_v}D_{2_v},v}(P')\}\right)\\
%\lambda_{b_{3_v}D_{3_v},v}(P')\} \right)\\
&=\sum_{v\in S} \left(  \lambda_{b_{1_v}D_{1_v},v}(P') 
%+ \lambda_{b_{2_v}D_{2_v},v}(P') + %\sum_{i = 3} ^ 4 
+ 3 \lambda_{b_{1_v}D_{1_v}\bigcap  b_{2_v}D_{2_v},v}(P')+O(1) \right)
\end{align*}
by Theorem \ref{thm: subscheme}. 
Now we shall control these terms. 
First of all, %since $D_{1_v}$ and $D_{2_v}$ do not have any irreducible components in common, 
by \cite[Theorem 3]{CZ04'} or \cite[Theorem 1.1]{EF08}, 
there exists a proper Zariski-closed subset $Z$ of $\bP^2$, such that we have 
\begin{equation}
    \label{eq: EF}
\sum_{v\in S}  \lambda_{b_{1_v}D_{1_v},v}(P') 
%+ \lambda_{b_{2_v}D_{2_v},v}(P') \right) 
\le (3 + \varepsilon) h_D(P')
\end{equation}
for all $P' \notin Z$ by the Schmidt Subspace Theorem. 
To control the other term, %we apply equidistribution results. 
note that $  b_{1_v}D_{1_v}\bigcap  b_{2_v}D_{2_v}$  %\bigcap b_{3_v}D_{3_v} $
is of the form $f^{n*}( b_i D_i \cap b_j D_j )$ for some $i,j \in \{0,1,2,3\}$ and for some $1\le b_i, b_j \le d^3$. 
Let  
$ Y:= b_i D_i \cap b_j D_j$. % \cap b_k D_k$ 
%= c_1 Q_1 + \dots  c_r Q_r$$
By Lemma \ref{lem: common component}, $Y$ is zero-dimensional. 
Write the subscheme
$$f^{n*}(Y) = Y_{-n, 1} + \dots + Y_{-n, s} $$
where $Y_{-n, \ell}$ are subschemes of $f^{n*}(Y)$ supported at distinct points 
$Q_{-n, \ell}$. 
For any ${ \ell} \neq {\ell'} $, 
we have $Y_{-n, \ell} \bigcap  Y_{-n, \ell'} = \emptyset$ and it follows from Theorem \ref{thm: subscheme} (applied to a finite extension of $k$) that 
$$\min\{ \lambda_{Y_{-n, \ell},v}, \lambda_{Y_{-n, \ell'}, v} \} \le C_{f,n, Y}$$
for some constant $C = C_{f,n,Y}$. 
We shall consider one subscheme $Y_{-n}$ among $ Y_{-n, 1}, \dots$, $Y_{-n, s}$ such that 
$$\lambda_{Y_{-n},v}(P')  = \max\{ \lambda_{Y_{-n, 1},v}(P'), \dots, \lambda_{Y_{-n, s}, v}(P')\}$$
Suppose $Y_{-n}$ is supported at one point $Q_{-n}$. 
By Proposition \ref{prop: vanishing}, 
the subscheme $Y_{-n}$ is contained in a (possibly non-reduced) hypersurface $D_{-n,v}$ of degree at most 
$  N := C_Y (\sqrt{d^2-1})^n $ where the implied constant $C_Y$ depends only on $Y$. 
Extending $k$ if necessary, we may assume that $D_{-n,v}$ is defined over $k$. 
Therefore the term 
\begin{equation}
\label{eq: gcd}
    \begin{aligned}
        \sum_{v \in S}  \lambda_{b_{1_v}D_{1_v}\bigcap  b_{2_v}D_{2_v}v}(P') 
        %\bigcap b_{3_v}D_{3_v},v}(P') 
        & =  \sum_{v \in S} \left(\lambda_{Y_{-n, 1},v}(P') +  \dots +  \lambda_{Y_{-n, \ell}, v}(P') 
        \right) \\
        & \le  \sum_{v \in S} \left( \lambda_{D_{-n,v}, v}(P') + C_{f,n,Y} \right)\\
        &\le |S| h_{\mathcal{O}(N)}(P')  + C_{S, f, n, Y}\\
        &=  |S| \frac{C_Y (\sqrt{d^2-1})^n} {d^n} \cdot h_D(P')  + C_{S, f, n, Y} \\
        &\le \varepsilon h_D(P') + C_{S, f, n, Y}
    \end{aligned}
\end{equation}
by making $h_{D'}(P)$ sufficiently large (which throws away finitely many points by the Northcott property). 
So we have 
\begin{equation}
    \label{eq: constant}
     C_{S, f, n, Y} \le \varepsilon h_D(P')
\end{equation}
for all $P'$ with sufficiently large $h_D(P')$. 
%Now consider the orbit $\{Q_{-n}, Q_{-n+1} := f(Q_{-n}), \dots, Q_0 = f^n(Q_{-n}) \in \mathrm{Supp}(Y)\}$. Since $Q_0 \in Y \subset H$ and $H$ does not contain any periodic point, a similar argument as in the proof of Lemma \ref{lem: common component} shows that the points in the orbit are all distinct. 

%We claim that for any given $\varepsilon > 0$, the coefficients $s_i$ are all bounded by $\varepsilon $. 

Combining (\ref{eq: EF}), (\ref{eq: gcd}) and (\ref{eq: constant}), 
whenever $P'  \notin Z$ has sufficiently large height, we have 
$$ 4h_D(P') \le (3 + \varepsilon +  6\varepsilon ) h_D(P'). $$
By the Northcott properly, the set of such $P'$ is also finite. 
\end{proof}

\subsection{The main theorem}

We now restate and prove the main theorem. 

\begin{theorem}
[=Theorem \ref{thm: main}]
    Let $k$ be a number field, let $S$ be a finite set of places of $k$ containing all the archimedean ones. Let $f$ be an endomorphism of $\bP^2$ defined over $k$ of degree at least $2$ and let $H$ be an irreducible divisor over $k$. 
    Let $R$ be  a set of $(H,S)$-integral points. 
    Assume that %the exceptional set $\mathcal{E}_f$ is empty    
    %the line $ H := \{x_0  = 0\}$ 
    $H$ is not exceptional and $H$ does not contain any  exceptional point. % and $H$ is not preperiodic, 
    Then  there is a positive integer $r$ such that for any initial point $P \in \bP^2(k)$ with Zariski dense orbit, 
%    and any set $R$ of $(H,S)$-integral points, 
    the set 
   $$  \{ m \in \mathbb{N}~|~f^{m}(P), f^{m + 1}(P)\dots, f^{m + r}(P)~\in  R \}$$
    is finite. 
\end{theorem}

\begin{proof}
%Let 
%    $$ B := \{ m \in \mathbb{N}~|~f^{m + n_0}(P), f^{m + n_0 + 1}(P)\dots, f^{m + n_0 + t}(P) \in  R \}. $$
   % It suffices to show the finiteness result with $f$ replaced by some iterate $f^t$ and $P$ replaced by every forward image $P, f(P), \dots, f^{t-1}(P)$. 
     We replace $f$ with an iterate $f^t$ so that $H$ is not totally ramified, replace $P$ with $P, f(P), \dots, f^{t-1}(P)$, and we shall prove the finiteness result for each of them.
     Let $D_{n} = f^{n*}(D')$ for all $n\in \mathbb{N}$. 
    Recall that in the proof of Lemma \ref{lem: common component}, we wrote $f^*(H) = aH + D'$ and showed that $D'$ is not periodic. 
    Since $H$ does not go through any exceptional point, neither does $D'$. 
    Let $R'$ be a set of $(D',S)$-integral points. 
%By Lemma \ref{lem: functoriality}, 
%the set $\{ f^m(P)~|~m \in B\}$ is contained in 
By Theorem \ref{thm: key}, there is an $n_0'$ such that for all $n \ge n_0'$, any set of $(D_n + D_{n+1} + D_{n+2} + D_{n+3},S)$-integral points is contained in the union of a proper Zariski-closed set $Z_n$ and a finite set.  
%Since the points $P, f(P), \dots, f^{t-1}(P)$ all have Zariski dense orbit, 
By Lemma \ref{lem: noetherian}, 
%There is an integer $n_0$ such that for the set  the subset $\{f^m(P)~|~m \in B\}$ of the orbitis contained in the union of $Z$ and a finite set.
there is a positive integer $r$ such that for all $P\in \bP^2(k)$ with Zariski dense orbit, the set 
    $$  \{ m \in \mathbb{N}~|~f^{m + n_0'}(P), f^{m + n_0' + 1}(P), \dots, f^{m + n_0' + r}(P) \in  R' \}$$
    is finite. 
    Since $\mathrm{Supp}(D') \subset \mathrm{Supp}(f^*(H))$, 
    by Lemma \ref{lem: functoriality}, the set 
    $$  \{ m \in \mathbb{N}~|~f^{m + n_0' + 1}(P),%f^{m + n_0}(P), 
    f^{m + n_0' + 2}(P), \dots, f^{m + n_0' + r + 1}(P) \in  R\}$$
    is finite. 
This yields the desired result. 
%    Now let $n_0 = n_0' + 1$.  
%Now we apply Lemma \ref{lem: noetherian} to conclude. 
\end{proof}

\begin{comment}
    We replace $f$ with $f^r$ and replace $P$ with $f^{a}(P)$, 
   and now the new orbit $O_f(P) \subset R$ is still Zariski dense. 
   Replacing $f$ again by an iterate, we may assume that all the totally ramified divisors of $f$ are exceptional, 
   and $H$ is either fixed (but not totally ramified) or non-periodic. 
   If $H$ is fixed, replace $H$ with $D'$ as defined in Lemma \ref{lem: common component}.  
   By the functoriality of local and global heights, 
   each point $P' := f^m(P)$ is $(D_n,S)$-integral where $D_n = f^{n*}(H)$ for any $n\in \mathbb{N}_+$. 
\end{comment}

\subsection{A generalization of Silverman's theorem}

In the case when the boundary divisor $H$ is invariant but not totally invariant, 
we give a direct generalization of Silverman's theorem.

\begin{theorem}
[=Theorem \ref{thm: Joe}]
    
    Let $k$ be a number field, let $S$ be a finite set of places of $k$ containing all the archimedean ones,  
    and let $f$ be an endomorphism of $\bP^2$ defined over $k$ of degree at least $2$.  
  %  Assume that %the exceptional set $\mathcal{E}_f$ is empty    
    Let $ H $ be an irreducible divisor over $k$ that is invariant but not exceptional and does not contain any exceptional points.  % and $H$ is not preperiodic, 
    Let $R$ be any set of $(H,S)$-integral points. 
    Then for any initial point $P \in \bP^2(k)$ with Zariski dense orbit, 
    the set 
    $\{ m \in \mathbb{N}~|~f^m(P) \in R \}$
    is finite. 
\end{theorem}

\begin{proof}
    Let  $\Lambda = \{ m \in \mathbb{N}~|~f^m(P) \in R \}$. 
    %Assume by the contrary that the set $\{ m \in \mathbb{N}~|~f^m(P) \in R\}$ were infinite. 
    We replace $f$ by an iterate so that $H$ is not totally ramified. 
    It suffices to show the finiteness result with $P$ replaced by every forward image of $P$. 
%    $\Lambda := \{ m \in \mathbb{N}~|~f^m(P) \in R\}$ is finite.
    Since $\{f^m(P)~|~m\in \Lambda\}$ is contained in a set of $(H,S)$-integral points, %, for  $n : = n_r + 1$, 
    by Lemma \ref{lem: functoriality}, 
    %up to finitely many exceptions, 
    for any fixed positive integer $n > 0$, 
    the set $\{f^{m-n}(P)~|~m \in \Lambda\}$ is contained in a set of $(f^{n*}(H), S)$-integral points. 
    Recall that in the proof of Lemma \ref{lem: common component}, we wrote $f^*(H) = aH + D'$ and showed
    that 
    $$ f^{n*}(H) = a^{n} H + a^{n-1} D' + \dots + af^{(n-2)*} (D') + f^{(n-1)*} (D') $$
    where $f^*(D'), f^{2*}(D'), \dots, f^{(n-1)*}(D')$ all have distinct irreducible components. 
    Therefore, $\{f^{m-n}(P)~|~m \in \Lambda\}$ is contained in a set of $(f^{*}(D') + 
    f^{2*}(D') + \dots + f^{(n-1)*}(D'), S)$-integral points. 
    Since $H$ is not exceptional and does not contain any exceptional point, 
    neither is $D'$. 
Let $R'$ be a set of $(D',S)$-integral points. 
    Theorem \ref{thm: main} tells us that there are positive integers $n_0, r$ such that the set
     $$ \Lambda' :=  \{ m\in \mathbb{N}~|~f^{m + n_0}(P), \dots, f^{m + n_0 + r}(P) \in R' \}$$
     is finite. 
     Fix $n \ge n_0 + r + 1$. Then the set 
     $\{ m-n~|~m\in \Lambda\}$ is a subset of $\Lambda'$ and is therefore finite. 
\end{proof}

% ==========================================
\section{A higher-dimensional result}
% ==========================================
\label{sec: higher}

\begin{theorem}
    \label{thm: higher}
    Let $f$ be an endomorphism of $\bP^n$ defined over a number field $k$ 
    and let $S$ be a finite set of places that includes all the archimedean ones. 
    Let $H$ be a hyperplane in $\bP^n$ defined over $k$ and let $R$ be a set of $(H,S)$-integral points. 
    Assume that $H$ does not contain any periodic points for $f$ and the orbit $O_f(P)$ is Zariski dense in $\bP^n$, 
    then there are positive integers $n_1, \dots, n_\ell$ such that the set
    $$ \{ m\in \mathbb{N}~|~f^{m+n_1}(P),\dots, f^{m+n_\ell}(P) \in R \}$$
    is finite. 
\end{theorem} 

\begin{proof}
%By assumption, we see that $H$ is itself not periodic under $f$. 
In light of \cite{Aut11} (or \cite{RW20}), we start by showing that there is a set of positive integers $ \{N_1, N_2\dots, N_{n+2}\}$ such that the divisors 
$f^{N_1*}(H), f^{N_2*}(H), \dots, f^{N_{n+2}*}(H)$ intersect properly. 
We find these $N_i$'s by induction. 

    First of all, simply choose $N_1 = 0$. 
    Since $H$ is not periodic, according to Lemma \ref{lem: common component}, 
    whenever $N_2 \neq 0$, 
    the divisors $f^{N_1*}(H) = H$ and $f^{N_2*}(H)$ do not have any irreducible component in common and therefore they intersect properly. 
    Assume that we have found $N_1, \dots, N_s$ and  
    the goal is to find ${N_{s+1}}$. 
    It suffices to show that for every subset $I$ of $\{N_1, \dots, N_s\}$ such that $1 \le \#I \le \min\{n,  s\}$ and
    for every irreducible component $Y$ of the corresponding intersection of the pullback 
    $ \bigcap_{i\in I} f^{N_i*}(H)$,  
    the set 
    $$B = \{ N \in \mathbb{N}~|~f^{N}(Y)~\text{is contained in}~H\}$$
    has Banach density $0$. 
 %   $f^{N_{s+1}}(Y)$ is not contained in $H$. 
 %   Let $E_1, \dots, E_s$ be the irreducible components of dimension . 
  Since there are finitely many $I$, 
  there are finitely many $Y$.  
    It will follow that there exists an $N_{s+1}$ with density $1$, such that for all $Y$ as above, we have
    $Y \not\subseteq f^{(N_{s+1})*}(H)$.  

    To prove the density result, choose a point $Q \in Y$. 
Since $H$ does not contain any periodic points, it does not contain any periodic subvarieties. 
Let $X = \overline{O_f(P)}$. 
    It follows that $X$ cannot be a subvariety of $H$. 
 %   The limit measure in Theorem \ref{thm: ergodic} is 
%    $$\frac{1}{n} \sum_{k=0}^{n-1} f^k_* \delta_x \to \frac{1}{r} (\delta_{y_1} + \delta_{y_2} + \cdots + \delta_{y_r})$$
%where $y_1, \ldots, y_r$ are generic points for subvarieties that form a periodic cycle for $f$. 
%Hence the closure of any $y_i$ is not contained in $H$. 
By Theorem \ref{thm: WeakDML}, the set 
$$\{ n\in \mathbb{N}~|~f^n(Q) \in H \cap X\} = 
\{ n\in \mathbb{N}~|~f^n(Q) \in H\}$$
is a set of Banach density zero. 
Now the result follows from Lemma \ref{lem: noetherian}. 
\end{proof}

% ==========================================
\section{Discussions}
% ==========================================
\label{sec: questions}

In our proof of Theorem \ref{thm: main}, we use the ascending chain condition to show that the exceptional set $Z_n$ stabilizes. 
If one can see more explicitly when $Z_n$ stabilizes, 
they might find an effective $r$. 

\begin{question}
    Can we find an effective integer $r$ in Theorem \ref{thm: main}? 
\end{question}

Another question is relevant to our assumption on exceptional points. 
Even when the boundary $H$ (and hence the pullbacks) goes through some exceptional point of $f$, 
the growth of the degree of the pullbacks might overcome the fact that they are highly concentrated at the exceptional point.   
\begin{question}
    Can we strengthen Theorems \ref{thm: main} and \ref{thm: Joe} 
    by eliminating the assumption that $H$ does not go through any exceptional points (and only assume that $H$ itself is not exceptional)? 
\end{question}

% ==========================================
\section*{Acknowledgment}
% ==========================================
We would like to thank Hao Wu for helpful discussions. 
The main idea of this paper was communicated during a conference at Harbin Institute of Technology in January 2026, 
and the majority of this article was written during the spring semester of 2026.  
AI was not used for any research purposes in the article.

\bibliography{refFile}{}
\bibliographystyle{amsalpha}

\Addresses

\end{document}